\documentclass[reqno,a4paper]{amsart}
\usepackage{amsmath,amstext,amssymb,amsfonts,amscd,amsthm}
\usepackage{geometry}
\usepackage{esint}
\usepackage{mathdots,mathrsfs,enumerate}
\usepackage{subfigure}
\usepackage{extarrows}
\usepackage{dsfont}
\usepackage{graphicx,xcolor}
\usepackage{tikz}
\usetikzlibrary{3d,calc,patterns,graphs,arrows}
\usepackage{tikz-cd,array,diagbox}

\colorlet{myblue}{blue!60!black}

\usepackage{hyperref}
\hypersetup{
    pdfpagemode=FullScreen,
    colorlinks=true,
    linkcolor=myblue,
    citecolor=myblue,
    urlcolor=purple
}

\numberwithin{equation}{section}

\newenvironment{proof*}{\noindent{\heiti 证明}}{\hfill\qed}%
\newtheorem{definition}{Definition}[section]

\newtheorem{lemma}{Lemma}[section]
\newtheorem{theorem}{Theorem}[section]
\newtheorem{corollary}{Corollary}[section]
\newtheorem{proposition}{Proposition}[section]

\newtheorem{remark}{Remark}[section]

\newcommand{\A}{\forall}

\newcommand{\p}{\partial}

\newcommand{\sm}{\setminus}

\newcommand{\abs}[1]{\left\vert#1\right\vert}
\newcommand{\norm}[1]{\left\Vert#1\right\Vert}
\newcommand{\set}[1]{\left\{#1\right\}}

\newcommand{\ol}{\overline}

\newcommand{\ra}{\rightarrow}

\newcommand{\op}[1]{\operatorname{#1}} 

\newcommand{\Z}{\mathbb Z}

\newcommand{\R}{\mathbb R}

\renewcommand{\a}{\alpha}

\renewcommand{\d}{\delta}

\newcommand{\ve}{\varepsilon}
\renewcommand{\th}{\theta}

\renewcommand{\l}{\lambda}
\renewcommand{\L}{\Lambda}

\newcommand{\s}{\sigma}

\newcommand{\vp}{\varphi}

\newcommand{\Om}{\Omega}
\allowdisplaybreaks[3]
\begin{document}

\title[Upper box dimension of the singular set for the surface growth model]
{An improved bound on the upper box dimension of the singular set for the surface growth model with external forcing}

\author{Yuqian Cheng}

\address{School of Mathematics and Center for Nonlinear Studies,
Northwest University, Xi'an, China}

\email{chengyuqian@stumail.nwu.edu.cn}

\date{\today}



\begin{abstract}
We establish a new regularity criterion for suitable weak solutions
to the one-dimensional surface growth model with external forcing.
More precisely, we prove that suitable weak solutions are H\"{o}lder continuous provided that
both the $L^{5/2,1}$~Lorentz norm of their spatial derivative and the forcing term are sufficiently small.
As a consequence, we show that the upper box dimension of the singular set is at most $11/10$, 
improving the previous bound of $7/6$ obtained in the unforced case by O\.{z}a\'{n}ski and Robinson (\emph{SIAM~J.~Math.~Anal.}, 2019).
\end{abstract}

\maketitle

\section{Introduction}
In this paper, we study the one-dimensional surface growth model with a forcing term
\begin{equation}\label{eqn.SGM-f}
u_t+u_{xxxx}+\p_{xx}u_x^2=f \quad \text{in}~Q_1,
\end{equation}
where $u$ represents the height of a crystalline layer, $f$ is a given external forcing term,
and $Q_1\subset\R\times\R$ denotes the unit biparabolic cylinder.
In the absence of forcing, \eqref{eqn.SGM-f} reduces to
\begin{equation}\label{eqn.SGM}
u_t+u_{xxxx}+\p_{xx}u_x^2=0.
\end{equation}
This model arises in the study of epitaxial thin film growth 
and shares several structural similarities with the three-dimensional Navier--Stokes equations.
O\.{z}a\'{n}ski and Robinson~\cite{OR19} adapted the blow-up method of \cite{LS99,L98}, 
originally developed for the Navier--Stokes equations,
to establish a partial regularity theory for suitable weak solutions of \eqref{eqn.SGM}.
In particular, they obtained the following $\ve$-regularity criteria:
there exists an absolute constant $\ve>0$ such that if $u$ is a suitable weak solution of \eqref{eqn.SGM} and
\begin{equation}\label{eqn.criteria-1}
\frac{1}{r^2}\int_{Q_r}|u_x|^3\,dxdt\leq\ve,
\end{equation}
then $u$ is H\"{o}lder continuous in $Q_{r/2}$.
Moreover, if either
\[
\limsup_{r\to0}\frac{1}{r}\int_{Q_r}u_{xx}^2\,dxdt\leq\ve
\quad \text{or} \quad
\limsup_{r\to0}\sup_{-r^4<t<r^4}\frac{1}{r}\int_{B_r}u^2\,dx\leq\ve,
\]
then $u$ is H\"{o}lder continuous in $Q_\rho$ for some $\rho>0$.
As a consequence,
they proved that the upper box dimension of the singular set is at most $7/6$ 
and its one-dimensional biparabolic Hausdorff measure is zero.
Here, the singular set consists of all points at which the solution fails to be H\"{o}lder continuous.
See also \cite{BOS21,C27,CY21,O19,WWLY24,WWH23,Y21} and the references therein for related results.

For the forced surface growth model,
Cheng, Li, and Wei~\cite{CLW26} used the compactness method introduced in \cite{W25} 
to establish a regularity criterion for \eqref{eqn.SGM-f}, 
analogous to the criterion \eqref{eqn.criteria-1} in the unforced case.
This criterion ensures the H\"{o}lder continuity of suitable weak solutions
under a smallness condition involving both the spatial derivative of the solution and the forcing term (see Lemma~\ref{lem.cubic}).

In this paper,
we establish a new regularity criterion for suitable weak solutions to \eqref{eqn.SGM-f} 
in terms of the $L^{5/2,1}$ Lorentz norm of $u_x$ (see Theorem~\ref{thm.Lorentz}).
As a consequence, 
we improve the bound for the upper box dimension of the singular set 
obtained in \cite{OR19} from $7/6\approx1.1667$ to $11/10=1.1$ (see Theorem~\ref{thm.box}).
Moreover, we relax the integrability requirement on $u_x$ in Lemma~\ref{lem.cubic} from $p=3$ to $5/2<p\leq3$ (see Corollary~\ref{cor.Lp}).
In particular, when $f=0$, this result also improves the regularity criterion~\eqref{eqn.criteria-1}.

\subsection{Main results}
Our main results are as follows.
The notion of suitable weak solutions (see Definition~\ref{def.sws})
and the scale-invariant quantities used below are introduced in Subsection~\ref{subsec.scale}.
 
\begin{theorem}\label{thm.Lorentz}
Let $u$ be a suitable weak solution of \eqref{eqn.SGM-f} with $f\in L^m(Q_1)$ for some $m>3/2$.
Then there exist $\ve_1=\ve_1(m)>0$ and $\a=\a(m)\in(0,1)$ such that, for any $0<r\leq1$, if
\[
L_r[u]+F_r[f]\leq\ve_1,
\]
then $u\in C^{\a,\a/4}(Q_{r/8})$.
\end{theorem}

As an application, we obtain an improved bound for the upper box dimension (see Definition~\ref{def.upper-box})
of the singular set of suitable weak solutions to \eqref{eqn.SGM-f}.
Here, the singular set consists of all points at which the solution is not H\"{o}lder continuous, i.e.,
\[
S_u^\a:=\big\{z\in Q_1:u\notin C^{\a,\a/4}(Q_r(z)),\ \A Q_r(z)\subset Q_1\big\},
\]
where $0<\a<1$ and the biparabolic cylinder $Q_r(z)$ is defined in \eqref{def.Q-r}.

\begin{theorem}\label{thm.box}
Let $u$ be a suitable weak solution of \eqref{eqn.SGM-f} with $f\in L^m(Q_1)$ for some $m>3/2$.
Then there exists $\a=\a(m)\in(0,1)$ such that
\[
\ol{\dim}_B(S_u^\a\cap K)\leq\frac{11}{10}
\]
for any compact set $K\subset Q_1$.
\end{theorem}

We also derive the following $L^p$ regularity criterion from Theorem~\ref{thm.Lorentz}.
Indeed, the conclusion follows directly from the embedding $L^p(Q_r)\hookrightarrow L^{5/2,1}(Q_r)$ for $p>5/2$.

\begin{corollary}\label{cor.Lp}
Let $u$ be a suitable weak solution of \eqref{eqn.SGM-f} with $f\in L^m(Q_1)$ for some $m>3/2$.
Let $5/2<p\leq3$. 
Then there exist $\ve_2=\ve_2(m,p)>0$ and $\a=\a(m)\in(0,1)$ such that, for any $0<r\leq1$, if
\[
W_r[u]+F_r[f]\leq\ve_2,
\]
then $u\in C^{\a,\a/4}(Q_{r/8})$.
\end{corollary}

\subsection{Suitable weak solutions and scale-invariant quantities}\label{subsec.scale}

\begin{definition}\label{def.sws}
A function $u$ is called a suitable weak solution of \eqref{eqn.SGM-f} if the following conditions hold:
\begin{enumerate}[\quad\rm(1\rm)]
\item
$u\in L^\infty(-1,1;L^2(B_1))\cap L^2(-1,1;H^2(B_1))$;

\item
$u$ satisfies \eqref{eqn.SGM-f} in the sense of distributions, i.e.,
\begin{equation}\label{eqn.weak-form}
\int_{Q_1}(u\vp_t-u_{xx}\vp_{xx}-u_x^2\vp_{xx}+f\vp)\,dxdt=0
\end{equation}
for any $\vp\in C_c^\infty(Q_1)$, where $f\in L^m(Q_1)$ with $m>3/2$;

\item
the local energy inequality holds:
\begin{align}
\frac{1}{2}\int_{B_1}u^2\vp\,dx+\int_{-1}^t\int_{B_1}u_{xx}^2\vp\,dxdt
\leq\int_{-1}^t\int_{B_1}&\bigg(\frac{1}{2}(\vp_t-\vp_{xxxx})u^2+2u_x^2\vp_{xx} \nonumber
\\
&-\frac{5}{3}u_x^3\vp_x-u_x^2u\vp_{xx}+fu\vp\bigg)\,dxdt \label{eqn.local-u}
\end{align}
for any nonnegative $\vp\in C_c^\infty(Q_1)$ and almost every $t\in(-1,1)$.
\end{enumerate}
\end{definition}

\begin{remark}
The model~\eqref{eqn.SGM-f} is invariant under the addition of constants,
that is, if $u$ is a suitable weak solution of \eqref{eqn.SGM-f},
then so is $u-a$ for any $a\in\R$.
\end{remark}

The model~\eqref{eqn.SGM-f} is invariant under the scaling transformation
\[
u^r(x,t):=u(rx,r^4t),\quad f^r(x,t):=r^4f(rx,r^4t),\quad 0<r\leq1.
\]
Accordingly, we introduce the following scale-invariant quantities:
\begin{align*}
W_r[u]&:=r\biggl(\fint_{Q_r}|u_x|^p\,dxdt\biggr)^{1/p},
\\
G_r[u]&:=r\biggl(\fint_{Q_r}|u_x|^3\,dxdt\biggr)^{1/3},
\\
N_r[u]&:=r\biggl(\fint_{Q_r}|u_x|^{10/3}\,dxdt\biggr)^{3/10},
\\
L_r[u]&:=\frac{1}{r}\norm{u_x}_{L^{5/2,1}(Q_r)},
\\
E_r[u]&:=\frac{1}{r}\int_{Q_r}u_{xx}^2\,dxdt,
\\
F_r[f]&:=r^4\biggl(\fint_{Q_r}|f|^m\,dxdt\biggr)^{1/m}.
\end{align*}
These quantities are invariant in the sense that $W_1[u^r]=W_r[u]$, and similarly for the others.
When the dependence on $u$ and $f$ is clear,
we abbreviate the notation by writing $W_r$, $G_r$, $N_r$, $L_r$, $E_r$, and $F_r$, respectively.

The paper is organized as follows.
In Section~\ref{sec.pre}, we introduce standard notation and collect preliminary lemmas.
Section~\ref{sec.iteration} is devoted to the proof of
Theorem~\ref{thm.Lorentz}.
Finally, in Section~\ref{sec.box}, we prove Theorem~\ref{thm.box}.

\section{Preliminaries}\label{sec.pre}

In this section, we introduce some notation and definitions
and recall several preliminary results that will be used throughout the paper.

\subsection{Notation and definitions}

For any $z=(x,t)\in\R\times\R$ and $r>0$, we define the biparabolic cylinder
\begin{equation}\label{def.Q-r}
Q_r(z):=B_r(x)\times(t-r^4,t+r^4)=(x-r,x+r)\times(t-r^4,t+r^4).
\end{equation}
For simplicity, we write $Q_r:=Q_r(0)$ and $B_r:=B_r(0)$, with $|Q_r|=4r^5$ and $|B_r|=2r$.

Given a locally integrable function $u$, we denote its spatial and space-time averages by
\[
u_{B_r}(t):=\fint_{B_r}u\,dx=\frac{1}{|B_r|}\int_{B_r}u(x,t)\,dx,
\quad
u_{Q_r}:=\fint_{Q_r}u\,dxdt=\frac{1}{|Q_r|}\int_{Q_r}u(x,t)\,dxdt.
\]

We denote by $\Z_+:=\set{1,2,3,\dots}$ the set of positive integers.

The symbol $C$ denotes a positive constant whose value may vary from line to line.

We use standard notation for Sobolev spaces.
In particular, $H^1(B_1)=W^{1,2}(B_1)$ and $H^2(B_1)=W^{2,2}(B_1)$,
where $W^{k,p}(B_1)$ denotes the Sobolev space of functions
whose weak derivatives up to order $k$ belong to $L^p(B_1)$.

For $\a\in(0,1)$, we denote by $C^{\a,\a/4}(Q_1)$ 
the parabolic H\"{o}lder space with H\"{o}lder exponents $\a$ in space and $\a/4$ in time.

Let $E$ be a measurable set, and let $1<p<\infty$ and $1\leq q<\infty$.
The Lorentz space $L^{p,q}(E)$ consists of all measurable functions $v$ for which the following quasi-norm is finite:
\[
\norm{v}_{L^{p,q}(E)}:=\biggl(\int_0^\infty\l^{q-1}\abs{\set{z\in E:|v(z)|>\l}}^{q/p}\,d\l\biggr)^{1/q}.
\]
In particular, for $q=1$, we have
\[
\norm{v}_{L^{p,1}(E)}=\int_0^\infty\abs{\set{z\in E:|v(z)|>\l}}^{1/p}\,d\l.
\]
By the layer-cake representation and Minkowski's integral inequality,
\begin{equation}\label{eqn.lorentz-embedding}
\norm{v}_{L^{5/2}(E)}\leq\norm{v}_{L^{5/2,1}(E)}.
\end{equation}
Moreover, by interpolation, for any $v\in L^2(E)\cap L^{10/3}(E)$,
we have
\begin{equation}\label{eqn.box-lorentz}
\norm{v}_{L^{5/2,1}(E)}\leq C\norm{v}_{L^2(E)}^{1/2}\norm{v}_{L^{10/3}(E)}^{1/2},
\end{equation}
where $C>0$ is an absolute constant.

\begin{definition}[Upper box dimension]\label{def.upper-box}
Let $E\subset\R^n$ be a nonempty bounded set.
The upper box dimension of $E$ is defined by
\[
\ol{\dim}_B(E):=n-\liminf_{\d\ra0^+}\frac{\ln|E_\d|}{\ln\d},
\]
where $E_\d:=\set{y\in\R^n:\op{dist}_{\R^n}(y,E)<\d}$ denotes the $\d$-neighborhood of $E$,
and $|E_\d|$ denotes its $n$-dimensional Lebesgue measure.
\end{definition}

\subsection{Preliminary lemmas}

We first recall the following regularity criterion for suitable weak solutions to \eqref{eqn.SGM-f},
which will play a key role in the proof of Theorem~\ref{thm.Lorentz}.

\begin{lemma}[{\cite[Theorem~1.1]{CLW26}}]\label{lem.cubic}
Let $u$ be a suitable weak solution of \eqref{eqn.SGM-f} with $f\in L^m(Q_1)$ for some $m>3/2$.
Then there exist constants $\ve^*_0=\ve^*_0(m)>0$ and $\a=\a(m)\in(0,1)$ such that, 
for any $0<r\leq1$, if
\[
G_r[u]+F_r[f]^{1/2}\leq\ve^*_0,
\]
then $u\in C^{\a,\a/4}(Q_{r/4})$.
\end{lemma}

\begin{lemma}[Gagliardo--Nirenberg inequalities, {\cite[Theorem~7.41]{L17}}]\label{lem.GN}
Let $v\in H^2(B_1)$. Then, for any $0<r\leq1$,
\begin{align}
\norm{v}_{L^{10}(B_r)}&\leq C\bigl(\norm{v_{xx}}_{L^2(B_r)}^{1/5}\norm{v}_{L^2(B_r)}^{4/5}+r^{-2/5}\norm{v}_{L^2(B_r)}\bigr),\label{eqn.GN-1}
\\
\norm{v_x}_{L^{10/3}(B_r)}&\leq C\bigl(\norm{v_{xx}}_{L^2(B_r)}^{3/5}\norm{v}_{L^2(B_r)}^{2/5}+r^{-6/5}\norm{v}_{L^2(B_r)}\bigr), \label{eqn.GN-2}
\end{align}
where $C>0$ is an absolute constant.
\end{lemma}

\begin{lemma}\label{lem.mean-int}
Let $\Om\subset\R^n$ be a bounded domain and let $1\leq p\leq\infty$.
If $g\in L^p(\Om)$, then
\[
\norm{g-g_\Om}_{L^p(\Om)}\leq2\norm{g-c}_{L^p(\Om)}
\]
for any $c\in\R$, where $g_\Om:=\fint_\Om g\,dx$.
In particular, if $p=2$, then
\begin{equation}\label{eqn.mean-int-2}
\norm{g-g_\Om}_{L^2(\Om)}\leq\norm{g-c}_{L^2(\Om)}
\end{equation}
for any $c\in\R$.
\end{lemma}

\section{Proof of Theorem~\ref{thm.Lorentz}}\label{sec.iteration}
In this section, we prove Theorem~\ref{thm.Lorentz}.
We first derive a local energy estimate for suitable weak solutions
and then establish a cubic estimate and an energy iteration lemma.
Finally, we combine these three results to give the proof of Theorem~\ref{thm.Lorentz}.

\subsection{Local energy estimate}
Motivated by the $L^3$-type biparabolic Poincar\'{e} inequality in \cite[Theorem~3.1]{OR19},
we establish the following $L^2$-type inequality.
 
\begin{lemma}[Biparabolic Poincar\'{e} inequality]\label{lem.mean}
Let $u$ be a suitable weak solution of \eqref{eqn.SGM-f} with $f\in L^m(Q_1)$.
Then there exists an absolute constant $C>0$ such that
\begin{equation}\label{eqn.mean}
\norm{u-u_{Q_1}}_{L^2(Q_1)}\leq C\bigl(\norm{u_x}_{L^2(Q_1)}+\norm{u_x}_{L^2(Q_1)}^2+\norm{f}_{L^m(Q_1)}\bigr).
\end{equation}
\end{lemma}

\begin{proof}
We divide the proof into three steps.

\emph{Step 1.}
Let $\s$ be a smooth cutoff function such that $\s=1$ in $B_{1/2}$,
$0\leq\s\leq1$ in $B_1$, and $\s=0$ outside $B_1$, with $|\p_x^k\s|\leq C_k$ for any $k\in\Z_+$.
Define the following weighted averages
\begin{equation}\label{eqn.weighted-averages}
u^\s(t):=\frac{\int_{B_1}u\s\,dx}{\int_{B_1}\s\,dx},
\quad
[u]^\s:=\frac{\int_{Q_1}u\s\,dxdt}{\int_{Q_1}\s\,dxdt}.
\end{equation}
Then
\[
u^\s(t)-[u]^\s=\frac{1}{2}\int_{-1}^1\bigl(u^\s(t)-u^\s(s)\bigr)\,ds.
\]
Squaring both sides and applying H\"older's inequality, we obtain
\begin{equation}\label{eqn.mean-difference}
\abs{u^\s(t)-[u]^\s}^2\leq\frac{1}{2}\int_{-1}^1\abs{u^\s(t)-u^\s(s)}^2\,ds.
\end{equation}
Moreover, by the Poincar\'e inequality and H\"older's inequality, we have
\begin{equation}\label{eqn.weighted-Poincare}
\norm{u-u^\s}_{L^2(B_1)}\leq\norm{u-u_{B_1}}_{L^2(B_1)}+\norm{u_{B_1}-u^\s}_{L^2(B_1)}\leq C\norm{u_x}_{L^2(B_1)}.
\end{equation}

\smallskip

\emph{Step 2.}
We claim that for almost every $s,\tau\in(-1,1)$,
\begin{equation}\label{eqn.mean-oscillation}
|u^\s(\tau)-u^\s(s)|^2\leq CM^2,
\end{equation}
where
\[
M:=\norm{u_x}_{L^2(Q_1)}+\norm{u_x}_{L^2(Q_1)}^2+\norm{f}_{L^m(Q_1)}.
\]
To this end, by choosing suitable test functions in \eqref{eqn.weak-form}, we obtain
\begin{equation}\label{eqn.weak}
\int_{B_1}(u(\tau)-u(s))\phi\,dx=\int_s^\tau\int_{B_1}(u_x\phi_{xxx}-u_x^2\phi_{xx}+f\phi)\,dxdt
\end{equation}
for any $\phi\in C_c^\infty(B_1)$ and almost every $s,\tau\in(-1,1)$ with $s<\tau$.

We now take
\[
\phi(x):=(u^\s(\tau)-u^\s(s))\s(x)
\]
as a test function in \eqref{eqn.weak} and estimate both sides separately.
By the definition of $u^\s$, we have
\[
\int_{B_1}(u(\tau)-u(s))\phi\,dx=|u^\s(\tau)-u^\s(s)|^2\int_{B_1}\s\,dx\geq|u^\s(\tau)-u^\s(s)|^2.
\]
On the other hand, since
\[
|\p_x^k\phi|\leq C_k|u^\s(\tau)-u^\s(s)|,\quad \A k\in\Z_+,
\]
it follows from H\"{o}lder's inequality and Young's inequality that
\begin{align*}
\int_s^\tau\int_{B_1}(u_x\phi_{xxx}-u_x^2\phi_{xx})\,dxdt
&\leq C|u^\s(\tau)-u^\s(s)|\int_{Q_1}(|u_x|+u_x^2)\,dxdt
\\
&\leq C|u^\s(\tau)-u^\s(s)|\bigl(\norm{u_x}_{L^2(Q_1)}+\norm{u_x}_{L^2(Q_1)}^2\bigr)
\\
&\leq\frac{1}{4}|u^\s(\tau)-u^\s(s)|^2+CM^2.
\end{align*}
For the forcing term, since $|Q_1|^{1-1/m}\leq4$, we have
\begin{align*}
\int_s^\tau\int_{B_1}f\phi\,dxdt
&\leq C|u^\s(\tau)-u^\s(s)|\int_{Q_1}|f|\,dxdt
\\
&\leq C|u^\s(\tau)-u^\s(s)||Q_1|^{1-1/m}\norm{f}_{L^m(Q_1)}
\\
&\leq\frac{1}{4}|u^\s(\tau)-u^\s(s)|^2+CM^2.
\end{align*}
Combining the above estimates yields the desired estimate~\eqref{eqn.mean-oscillation}.

\smallskip

\emph{Step 3.}
By \eqref{eqn.mean-difference} and \eqref{eqn.mean-oscillation},
we obtain
\[
|u^\s(\tau)-[u]^\s|^2\leq\frac{1}{2}\int_{-1}^1|u^\s(\tau)-u^\s(s)|^2\,ds\leq CM^2.
\]
Combining this estimate with \eqref{eqn.mean-int-2} and \eqref{eqn.weighted-Poincare} gives
\begin{align*}
\norm{u-u_{Q_1}}_{L^2(Q_1)}
&\leq\norm{u-[u]^\s}_{L^2(Q_1)}
\\
&\leq\norm{u-u^\s}_{L^2(Q_1)}+\norm{u^\s-[u]^\s}_{L^2(Q_1)}
\\
&\leq C\norm{u_x}_{L^2(Q_1)}+CM
\\
&\leq CM.
\end{align*}
This completes the proof.
\end{proof}

We next establish interpolation estimates and bounds for the lower-order terms arising from the local energy inequality.
For $0<\rho\leq1$, define
\[
\mathcal{E}_\rho:=\sup_{-\rho^4<t<\rho^4}\int_{B_\rho}|u-u_{Q_1}|^2\,dx+\int_{Q_\rho}u_{xx}^2\,dxdt.
\]

\begin{lemma}[Interpolation and lower-order estimates]\label{lem.cut}
Let $u$ be a suitable weak solution of \eqref{eqn.SGM-f} with $f\in L^m(Q_1)$.
Then for any $0<\rho\leq1$, we have
\begin{equation}\label{eqn.interp}
\norm{u-u_{Q_1}}_{L^{10}(Q_\rho)}+\norm{u_x}_{L^{10/3}(Q_\rho)}\leq C\mathcal{E}_\rho^{1/2}.
\end{equation}
Moreover, for any $0<r<\rho\leq1$ and any $\ve>0$, we have
\begin{align}
&\quad\,\frac{1}{(\rho-r)^4}\int_{Q_\rho}|u-u_{Q_1}|^2\,dxdt \nonumber
\\
&\quad\,+\frac{1}{(\rho-r)^2}\int_{Q_\rho}(u_x^2+|u-u_{Q_1}|u_x^2)\,dxdt+\int_{Q_\rho}|f(u-u_{Q_1})|\,dxdt \nonumber
\\
&\leq\ve\mathcal{E}_\rho+\frac{C_\ve}{(\rho-r)^8}\bigl(\norm{u_x}_{L^2(Q_1)}^2+\norm{u_x}_{L^2(Q_1)}^6+\norm{f}_{L^m(Q_1)}^2\bigr). \label{eqn.lower}
\end{align}
\end{lemma}

\begin{proof}
Applying \eqref{eqn.GN-1} to $u-u_{Q_1}$ and integrating in time, we obtain
\begin{align*}
\int_{Q_\rho}|u-u_{Q_1}|^{10}\,dxdt
&=\int_{-\rho^4}^{\rho^4}\norm{u-u_{Q_1}}_{L^{10}(B_\rho)}^{10}\,dt
\\
&\leq C\int_{-\rho^4}^{\rho^4}\bigl(\norm{u_{xx}}_{L^2(B_\rho)}^2\norm{u-u_{Q_1}}_{L^2(B_\rho)}^8+\rho^{-4}\norm{u-u_{Q_1}}_{L^2(B_\rho)}^{10}\bigr)\,dt
\\
&\leq C\mathcal{E}_\rho^4\int_{Q_\rho}u_{xx}^2\,dxdt+C\mathcal{E}_\rho^5
\\
&\leq C\mathcal{E}_\rho^5.
\end{align*}
Similarly, applying \eqref{eqn.GN-2} to $u-u_{Q_1}$ and integrating in time, we obtain
\[
\int_{Q_\rho}|u_x|^{10/3}\,dxdt\leq C\mathcal{E}_\rho^{5/3}.
\]
This proves \eqref{eqn.interp}.

We now prove \eqref{eqn.lower}. First, by \eqref{eqn.mean}, we have
\begin{align*}
\int_{Q_\rho}|u-u_{Q_1}|^2\,dxdt&\leq\int_{Q_1}|u-u_{Q_1}|^2\,dxdt
\\
&\leq C\bigl(\norm{u_x}_{L^2(Q_1)}^2+\norm{u_x}_{L^2(Q_1)}^4+\norm{f}_{L^m(Q_1)}^2\bigr)
\\
&\leq C\bigl(\norm{u_x}_{L^2(Q_1)}^2+\norm{u_x}_{L^2(Q_1)}^6+\norm{f}_{L^m(Q_1)}^2\bigr).
\end{align*}
Therefore,
\begin{align*}
&\quad\,\frac{1}{(\rho-r)^4}\int_{Q_\rho}|u-u_{Q_1}|^2\,dxdt+\frac{1}{(\rho-r)^2}\int_{Q_\rho}u_x^2\,dxdt
\\
&\leq\frac{C}{(\rho-r)^4}\bigl(\norm{u_x}_{L^2(Q_1)}^2+\norm{u_x}_{L^2(Q_1)}^6+\norm{f}_{L^m(Q_1)}^2\bigr).
\end{align*}
Next, by H\"{o}lder's inequality, interpolation and \eqref{eqn.interp}, we have
\begin{align*}
\int_{Q_\rho}|u-u_{Q_1}|u_x^2\,dxdt
&\leq\norm{u-u_{Q_1}}_{L^{10}(Q_\rho)}\norm{u_x}_{L^{20/9}(Q_\rho)}^2
\\
&\leq\norm{u-u_{Q_1}}_{L^{10}(Q_\rho)}\norm{u_x}_{L^2(Q_\rho)}^{3/2}\norm{u_x}_{L^{10/3}(Q_\rho)}^{1/2}
\\
&\leq C\norm{u_x}_{L^2(Q_1)}^{3/2}\mathcal{E}_\rho^{3/4}.
\end{align*}
It follows from Young's inequality that
\begin{align*}
\frac{1}{(\rho-r)^2}\int_{Q_\rho}|u-u_{Q_1}|u_x^2\,dxdt
&\leq\frac{C}{(\rho-r)^2}\norm{u_x}_{L^2(Q_1)}^{3/2}\mathcal{E}_\rho^{3/4}
\\
&\leq\frac{\ve}{2}\mathcal{E}_\rho+\frac{C_\ve}{(\rho-r)^8}\norm{u_x}_{L^2(Q_1)}^6.
\end{align*}
Finally, since $m\geq3/2$, we have $m'\leq3$, where $1/m+1/m'=1$.
By H\"{o}lder's inequality, \eqref{eqn.interp} and Young's inequality,
\begin{align*}
\int_{Q_\rho}|f(u-u_{Q_1})|\,dxdt
&\leq\norm{f}_{L^m(Q_\rho)}\norm{u-u_{Q_1}}_{L^{m'}(Q_\rho)}
\\
&\leq C\norm{f}_{L^m(Q_1)}\norm{u-u_{Q_1}}_{L^{10}(Q_\rho)}
\\
&\leq C\norm{f}_{L^m(Q_1)}\mathcal{E}_\rho^{1/2}
\\
&\leq\frac{\ve}{2}\mathcal{E}_\rho+C_\ve\norm{f}_{L^m(Q_1)}^2.
\end{align*}
Combining the above estimates and using $0<\rho-r<1$ gives \eqref{eqn.lower}.
\end{proof}

We now use Lemma~\ref{lem.cut} to derive the following local energy estimate.

\begin{lemma}[Local energy estimate]\label{lem.Lorentz-energy}
Let $u$ be a suitable weak solution of \eqref{eqn.SGM-f} with $f\in L^m(Q_1)$.
Then, for any $0<r<\rho\leq1$,
\begin{equation}\label{eqn.Lorentz-energy}
\mathcal{E}_r\leq
\frac{1}{8}\mathcal{E}_\rho+\frac{C}{\rho-r}\int_{Q_\rho}|u_x|^3\,dxdt+\frac{C}{(\rho-r)^8}
\bigl(\norm{u_x}_{L^2(Q_1)}^2+\norm{u_x}_{L^2(Q_1)}^6+\norm{f}_{L^m(Q_1)}^2\bigr),
\end{equation}
where $C>0$ is an absolute constant.
\end{lemma}

\begin{proof}
Let $\phi\in C_c^\infty(Q_\rho)$ be a smooth cutoff function
such that $\phi=1$ in $Q_r$, $0\leq\phi\leq1$ in $Q_\rho$, and $\phi=0$ outside $Q_\rho$, 
with $|\phi_t|\leq C(\rho-r)^{-4}$ and $|\p_x^k\phi|\leq C_k(\rho-r)^{-k}$ for any $k\in\Z_+$.
Since $u-u_{Q_1}$ satisfies the local energy inequality~\eqref{eqn.local-u},
taking $\phi$ as a test function yields
\begin{align*}
\mathcal{E}_r
&\leq\frac{C}{(\rho-r)^4}\int_{Q_\rho}|u-u_{Q_1}|^2\,dxdt+\frac{C}{(\rho-r)^2}\int_{Q_\rho}(u_x^2+|u-u_{Q_1}|u_x^2)\,dxdt
\\
&\quad+\frac{C}{\rho-r}\int_{Q_\rho}\abs{u_x}^3\,dxdt+C\int_{Q_\rho}|f(u-u_{Q_1})|\,dxdt.
\end{align*}
By Lemma~\ref{lem.cut}, for any $\ve>0$, we have
\[
\mathcal{E}_r
\leq 
C\ve\mathcal{E}_\rho+\frac{C}{\rho-r}\int_{Q_\rho}|u_x|^3\,dxdt+\frac{C_\ve}{(\rho-r)^8}
\bigl(\norm{u_x}_{L^2(Q_1)}^2+\norm{u_x}_{L^2(Q_1)}^6+\norm{f}_{L^m(Q_1)}^2\bigr).
\]
Choosing $\ve>0$ sufficiently small so that $C\ve\leq1/8$ gives the desired estimate~\eqref{eqn.Lorentz-energy}.
\end{proof}

\subsection{Cubic estimate and energy iteration lemma}
In this subsection, we establish a cubic estimate involving 
a summable sequence of coefficients arising from the Lorentz space structure.
The idea of constructing such a sequence is motivated by the atomic decomposition of Lorentz spaces
used by Wang, Wu, and Zhang~\cite{WWZ24} in their study of the three-dimensional Navier--Stokes equations.

\begin{lemma}[Cubic estimate]\label{lem.level}
Let $v$ be a measurable function on $Q_1$ satisfying $\norm{v}_{L^{5/2,1}(Q_1)}\leq1$.
Then there exists a nonnegative sequence $\set{a_j}_{j=0}^\infty$ depending only on $v$ such that
\begin{equation}\label{eqn.level-sum}
\sum_{j=0}^\infty a_j\leq 10.
\end{equation}
Moreover, given $C_0>0$, for any $M\geq1$ and any measurable set $E\subset Q_1$, if
\[
\int_E|v|^{10/3}\,dxdt\leq C_0M^{5/3},
\]
then there exists $j_0\in\Z_{\geqslant0}$ such that $2^{j_0}\leq M<2^{j_0+1}$ and
\begin{equation}\label{eqn.level-cubic}
\int_E|v|^3\,dxdt\leq CMa_{j_0},
\end{equation}
where $C=C(C_0)>0$.
\end{lemma}

\begin{proof}
For each $i\in\Z$, set
\[
A_i:=\set{z\in Q_1:2^i<|v(z)|\leq2^{i+1}}.
\]
By the definition of the Lorentz norm, we have
\begin{align*}
1\geq\norm{v}_{L^{5/2,1}(Q_1)}
&=\int_0^\infty|\set{z\in Q_1:|v(z)|>\l}|^{2/5}\,d\l
\\
&=\sum_{i\in\Z}\int_{2^{i-1}}^{2^i}|\set{z\in Q_1:|v(z)|>\l}|^{2/5}\,d\l
\\
&\geq\frac{1}{2}\sum_{i\in\Z}2^i|A_i|^{2/5}.
\end{align*}
Hence,
\begin{equation}\label{eqn.level-Lorentz}
\sum_{i\in\Z}2^i|A_i|^{2/5}\leq2.
\end{equation}

For each $j\in\Z_{\geq0}$, define
\[
a_j:=\sum_{i\in\Z}\min\set{2^{3i-j}|A_i|,2^{-i/3+2j/3}}.
\]
One can check that, for each $i\in\Z$,
\begin{equation}\label{eqn.level-min}
\sum_{j=0}^\infty\min\set{2^{3i-j}|A_i|,2^{-i/3+2j/3}}\leq5\cdot2^i|A_i|^{2/5}.
\end{equation}
Therefore, by \eqref{eqn.level-min} and \eqref{eqn.level-Lorentz}, we have
\[
\sum_{j=0}^\infty a_j=\sum_{i\in\Z}\sum_{j=0}^\infty\min\set{2^{3i-j}|A_i|,2^{-i/3+2j/3}}\leq5\sum_{i\in\Z}2^i|A_i|^{2/5}\leq10.
\]
This proves \eqref{eqn.level-sum}. 
 
We next prove \eqref{eqn.level-cubic}.
Since $M\geq1$, there exists $j_0\in\Z_{\geq0}$ such that $2^{j_0}\leq M<2^{j_0+1}$.
By the definition of $A_i$,
\[
\int_{A_i\cap E}|v|^3\,dxdt\leq8\cdot2^{3i}|A_i|.
\]
On the other hand, since $|v|>2^i$ on $A_i$, we have
\[
\int_{A_i\cap E}|v|^3\,dxdt\leq2^{-i/3}\int_E |v|^{10/3}\,dxdt\leq C_0 2^{-i/3}M^{5/3}.
\]
Therefore,
\begin{align*}
\int_E |v|^3\,dxdt
&=\sum_{i\in\Z}\int_{A_i\cap E}|v|^3\,dxdt
\\
&\leq\sum_{i\in\Z}\min\set{8\cdot2^{3i}|A_i|,C_0 2^{-i/3}M^{5/3}}
\\
&\leq CM\sum_{i\in\Z}\min\set{2^{3i-j_0}|A_i|,2^{-i/3+2j_0/3}}
\\
&=CMa_{j_0},
\end{align*}
where $C:=\max\set{8,2^{2/3}C_0}$.
This proves \eqref{eqn.level-cubic} and completes the proof.
\end{proof}
 
We next establish an energy iteration lemma that enables us to control the local energy.

\begin{lemma}[Energy iteration lemma]\label{lem.energy-iteration}
Let $\Phi:[3/4,1]\to[1,\infty)$ be a nondecreasing function with $\Phi(1)<\infty$.
Let $\set{a_j}_{j=0}^\infty$ be a nonnegative sequence satisfying $\sum_{j=0}^\infty a_j\leq10$.
Then, given $C_1>0$, there exist constants $\ve_0=\ve_0(C_1)>0$ and $C=C(C_1)>0$ such that if
\begin{equation}\label{eqn.energy-iteration}
\Phi(r)\leq\biggl(\frac{1}{8}+\frac{C_1\ve_0 a_{j_0}}{\rho-r}\biggr)\Phi(\rho)+\frac{C_1}{(\rho-r)^8}
\end{equation}
for all $3/4\leq r<\rho\leq1$,
where $j_0\in\Z_{\geq0}$ satisfies $2^{j_0}\leq\Phi(\rho)<2^{j_0+1}$, then
\[
\Phi(3/4)\leq C.
\]
\end{lemma}
 
\begin{proof}
We argue by backward induction.
Choose $\eta=\eta(C_1)>1$ sufficiently large so that
\[
\frac{C_1}{\eta^8}\leq\frac{C_1}{\eta}\leq\frac{1}{8}.
\]
Next, choose $\ve_0=\ve_0(\eta)>0$ sufficiently small so that
\[
10\eta\ve_0\leq\frac{1}{8}.
\]
For each $j\in\Z_{\geq0}$, set
\begin{equation}\label{eqn.energy-gap}
b_j:=\eta\bigl(2^{-j/8}+\ve_0 a_j\bigr).
\end{equation}
Choose an integer $j^*=j^*(\eta)>0$ sufficiently large so that
\[
\eta\sum_{j=j^*}^\infty2^{-j/8}\leq\frac{1}{8}.
\]
Hence,
\begin{equation}\label{eqn.energy-gap-sum}
0<\sum_{j=j^*}^\infty b_j=\eta\sum_{j=j^*}^\infty2^{-j/8}+\eta\ve_0\sum_{j=j^*}^\infty a_j\leq\frac{1}{4}.
\end{equation}

For each $j\geq j^*$, define
\[
\rho_j:=1-\sum_{k=j}^\infty b_k.
\]
Then, by \eqref{eqn.energy-gap-sum},
\[
\frac{3}{4}\leq\rho_{j^*}\leq\cdots\leq\rho_j<\rho_{j+1}<\cdots<\rho_\infty=1,\quad \rho_{j+1}-\rho_j=b_j.
\]
We claim that
\begin{equation}\label{eqn.energy-reduction}
\Phi(\rho_j)<2^j,\quad \A j\geq j^*.
\end{equation}
Since $\Phi(1)<\infty$, there exists $j^*_1>j^*$ such that $\Phi(1)<2^{j^*_1}$.
By the monotonicity of $\Phi$, we have
\[
\Phi(\rho_j)\leq\Phi(1)<2^{j^*_1}\leq2^j,\quad \A j\geq j^*_1.
\]
This implies that \eqref{eqn.energy-reduction} holds for all $j\geq j^*_1$.

It remains to prove \eqref{eqn.energy-reduction} for $j^*\leq j<j^*_1$.
Suppose that $\Phi(\rho_{j+1})<2^{j+1}$ for some $j^*\leq j<j^*_1$.
We aim to prove that $\Phi(\rho_j)<2^j$.

\smallskip

(1) 
If $\Phi(\rho_{j+1})<2^j$, then the monotonicity of $\Phi$ gives $\Phi(\rho_j)\leq\Phi(\rho_{j+1})<2^j$.

\smallskip

(2) 
If $2^j\leq\Phi(\rho_{j+1})<2^{j+1}$, then by \eqref{eqn.energy-gap} and the choice of $\eta$, we have
\[
\frac{C_1\ve_0 a_j}{b_j}\leq\frac{C_1}{\eta}\leq\frac{1}{8},
\quad
\frac{C_1}{b_j^8}\leq\frac{C_1}{\eta^8}2^j\leq\frac{1}{8}\Phi(\rho_{j+1}).
\]
Taking $r=\rho_j$, $\rho=\rho_{j+1}$ and $j_0=j$ in \eqref{eqn.energy-iteration}, we obtain
\[
\Phi(\rho_j)
\leq\biggl(\frac{1}{8}+\frac{C_1\ve_0 a_j}{b_j}\biggr)\Phi(\rho_{j+1})+\frac{C_1}{b_j^8}
\leq\frac{3}{8}\Phi(\rho_{j+1})<\frac{3}{8}\,2^{j+1}<2^j.
\]
This completes the induction and proves \eqref{eqn.energy-reduction}.
Finally, by the monotonicity of $\Phi$, we have
\[
\Phi(3/4)\leq\Phi(\rho_{j^*})<2^{j^*}=:C,
\]
where $C=C(\eta)$ and hence depends only on $C_1$.
This finishes the proof.
\end{proof}

\subsection{Regularity criterion in terms of Lorentz norm}

\begin{proposition}\label{prop.Lorentz}
There exist constants $\ve_1=\ve_1(m)\in(0,1)$ and $\a=\a(m)\in(0,1)$ such that if
\[
L_1[u]+F_1[f]\leq\ve_1,
\]
then $u\in C^{\a,\a/4}(Q_{1/8})$.
\end{proposition}

\begin{proof}
Let $\ve_1\in(0,1)$ be fixed later.
By H\"{o}lder's inequality and the embedding~\eqref{eqn.lorentz-embedding}, we have
\[
\norm{u_x}_{L^2(Q_1)}\leq C\norm{u_x}_{L^{5/2}(Q_1)}\leq C\norm{u_x}_{L^{5/2,1}(Q_1)}\leq C\ve_1.
\]
By the definition of $F_1[f]$, we have
\begin{equation}\label{eqn.Lorentz-force}
\norm{f}_{L^m(Q_1)}=4^{1/m}F_1[f]\leq3\ve_1.
\end{equation}
Set
\[
v:=\frac{u_x}{\ve_1},\quad \Phi(\rho):=\frac{\mathcal{E}_\rho}{\ve_1^2}.
\]
We next prove that, for $\ve_1$ sufficiently small,
\begin{equation}\label{eqn.Lorentz-claim}
\Phi(3/4)\leq C,
\end{equation}
where $C>0$ is an absolute constant. We consider the following two cases:

\smallskip

(1) $\Phi(\rho)<1$ for some $\rho\in[3/4,1]$.
By the monotonicity of $\Phi$, we have
\[
\Phi(3/4)\leq\Phi(\rho)<1,
\]
which proves \eqref{eqn.Lorentz-claim}.

\smallskip

(2) 
$\Phi(\rho)\geq1$ for all $\rho\in[3/4,1]$. By the hypothesis, we have
\[
\norm{v}_{L^{5/2,1}(Q_1)}=\frac{1}{\ve_1}\norm{u_x}_{L^{5/2,1}(Q_1)}=\frac{L_1[u]}{\ve_1}\leq1.
\]
By \eqref{eqn.interp}, we have
\[
\int_{Q_\rho}|v|^{10/3}\,dxdt=\frac{1}{\ve_1^{10/3}}\int_{Q_\rho}|u_x|^{10/3}\,dxdt\leq C\Phi(\rho)^{5/3},
\]
where $C>0$ is independent of $\ve_1$.
By Lemma~\ref{lem.level}, 
there exists a nonnegative sequence $\set{a_j}_{j=0}^\infty$ depending only on $v$ such that $\sum_{j=0}^\infty a_j\leq10$,
and
\begin{equation}\label{eqn.Lorentz-cubic}
\int_{Q_\rho}|v|^3\,dxdt\leq C\Phi(\rho)a_{j_0}
\end{equation}
for all $3/4\leq\rho\leq1$, where $j_0\in\Z_{\geq0}$ satisfies $2^{j_0}\leq\Phi(\rho)<2^{j_0+1}$.

On the other hand, since $\ve_1<1$, we have
\[
\norm{u_x}_{L^2(Q_1)}^2+\norm{u_x}_{L^2(Q_1)}^6+\norm{f}_{L^m(Q_1)}^2\leq C(\ve_1^2+\ve_1^6)\leq C\ve_1^2.
\]
Dividing \eqref{eqn.Lorentz-energy} by $\ve_1^2$ gives
\[
\Phi(r)\leq\frac{1}{8}\Phi(\rho)+\frac{C\ve_1}{\rho-r}\int_{Q_\rho}|v|^3\,dxdt+\frac{C}{(\rho-r)^8}.
\]
Combining this with \eqref{eqn.Lorentz-cubic}, we obtain
\[
\Phi(r)\leq\biggl(\frac{1}{8}+\frac{C_1\ve_1 a_{j_0}}{\rho-r}\biggr)\Phi(\rho)+\frac{C_1}{(\rho-r)^8}
\]
for all $3/4\leq r<\rho\leq1$, where $C_1>0$ is an absolute constant.
Let $\ve_0=\ve_0(C_1)>0$ be the constant from Lemma~\ref{lem.energy-iteration}.
Choosing $\ve_1>0$ sufficiently small such that $\ve_1\leq\ve_0$ and applying Lemma~\ref{lem.energy-iteration},
we obtain the desired estimate~\eqref{eqn.Lorentz-claim}.

We next employ the bound~\eqref{eqn.Lorentz-claim} to obtain the smallness condition in Lemma~\ref{lem.cubic} by choosing $\ve_1$ even smaller, 
thereby establishing the H\"{o}lder continuity of the solution.
Indeed, from \eqref{eqn.Lorentz-claim},
\[
\mathcal{E}_{3/4}\leq C\ve_1^2.
\]
By H\"{o}lder's inequality and \eqref{eqn.interp}, we obtain
\[
G_{1/2}[u]\leq C\norm{u_x}_{L^3(Q_{3/4})}\leq C\norm{u_x}_{L^{10/3}(Q_{3/4})}\leq C\mathcal{E}_{3/4}^{1/2}\leq C\ve_1.
\]
Moreover, by the definition of $F_{1/2}[f]$ and \eqref{eqn.Lorentz-force},
\[
F_{1/2}[f]^{1/2}\leq C\norm{f}_{L^m(Q_1)}^{1/2}\leq C\ve_1^{1/2}.
\]
Let $\ve_0^*$ be the constant from Lemma~\ref{lem.cubic}.
Choose $\ve_1$ sufficiently small so that
\[
0<\ve_1\leq\min\bigg\{\frac{1}{2},\ve_0,\frac{\ve_0^*}{2C},\biggl(\frac{\ve_0^*}{2C}\biggr)^2\bigg\}.
\]
Then
\[
G_{1/2}[u]+F_{1/2}[f]^{1/2}\leq\ve_0^*.
\]
By Lemma~\ref{lem.cubic}, we conclude that $u\in C^{\a,\a/4}(Q_{1/8})$. This completes the proof.
\end{proof}

\begin{proof}[Proof of Theorem~\ref{thm.Lorentz}]
Consider the natural scaling
\[
u^r(x,t)=u(rx,r^4t),\quad f^r(x,t)=r^4f(rx,r^4t).
\]
Then
\[
L_1[u^r]+F_1[f^r]=L_r[u]+F_r[f]\leq\ve_1.
\]
By Proposition~\ref{prop.Lorentz}, 
we have $u^r\in C^{\a,\a/4}(Q_{1/8})$, and hence $u\in C^{\a,\a/4}(Q_{r/8})$.
\end{proof}

\section{Proof of Theorem~\ref{thm.box}}\label{sec.box}
In this section, we first use Theorem~\ref{thm.Lorentz} to derive a regularity criterion involving two energy quantities
and then use this criterion to establish an improved upper bound on the upper box dimension of the singular set.

\subsection{A regularity criterion involving two energy quantities}
We first introduce weighted averages of the spatial derivative $u_x$ as in \eqref{eqn.weighted-averages}.
For any $0<r\leq1$, let $\s$ be a smooth cutoff function such that $\s=1$ in $B_{r/2}$,
$0\leq\s\leq1$ in $B_r$, and $\s=0$ outside $B_r$, with $|\p_x^k\s|\leq C_kr^{-k}$ for any $k\in\Z_+$.
Define
\begin{equation}\label{eqn.box-weighted-averages}
(u_x)_r^\s(t):=\frac{\int_{B_r}u_x\s\,dx}{\int_{B_r}\s\,dx},
\quad
[u_x]_r^\s:=\frac{\int_{Q_r}u_x\s\,dxdt}{\int_{Q_r}\s\,dxdt}.
\end{equation}
Arguing as in \eqref{eqn.mean-difference}, we obtain
\begin{equation}\label{eqn.box-mean-difference}
|(u_x)_r^\s(t)-[u_x]_r^\s|^2\leq\frac{1}{2r^4}\int_{-r^4}^{r^4}|(u_x)_r^\s(t)-(u_x)_r^\s(s)|^2\,ds.
\end{equation}
Moreover, by H\"{o}lder's inequality, we have
\begin{equation}\label{eqn.box-mean-average}
|[u_x]_r^\s|\leq Cr^{-3/2}\norm{u_x}_{L^{10/3}(Q_r)}\leq Cr^{-1}N_r.
\end{equation}

We now estimate the above weighted spatial averages.
\begin{lemma}\label{lem.box-mean}
Let $u$ be a suitable weak solution of \eqref{eqn.SGM-f} with $f\in L^m(Q_1)$ for some $m>3/2$.
Then for any $0<r\leq1$, we have
\begin{equation}\label{eqn.box-mean}
\sup_{t\in(-r^4,r^4)}|(u_x)_r^\s(t)|\leq\frac{C}{r}\bigl(E_r^{1/2}+E_r^{1/2}N_r+N_r+F_r\bigr).
\end{equation}
Moreover, for any $0<\th\leq1$ and any $0<r\leq1$, we have
\begin{align}
&\norm{u_x-(u_x)_r^\s}_{L^2(Q_{\th r})}\leq C\th^{1/2}r^{3/2}E_r^{1/2}, \label{eqn.box-osc-2}
\\
&\norm{u_x-(u_x)_r^\s}_{L^{10/3}(Q_{\th r})}\leq Cr^{1/2}N_r, \label{eqn.box-osc-10-3}
\end{align}
where $C>0$ is an absolute constant.
\end{lemma}

\begin{proof}
We first prove that for almost every $s,\tau\in(-r^4,r^4)$,
\begin{equation}\label{eqn.box-mean-time}
|(u_x)_r^\s(\tau)-(u_x)_r^\s(s)|^2\leq\frac{C}{r^2}M^2,
\end{equation}
where
\[
M:=E_r^{1/2}+E_r^{1/2}N_r+F_r.
\]
To this end, we take
\[
\phi(x):=-((u_x)_r^\s(\tau)-(u_x)_r^\s(s))\s_x(x)
\]
as a test function in \eqref{eqn.weak} and estimate both sides separately.
Integration by parts gives
\begin{align*}
\int_{B_r}(u(\tau)-u(s))\phi\,dx
&=((u_x)_r^\s(\tau)-(u_x)_r^\s(s))\int_{B_r}(u_x(\tau)-u_x(s))\s\,dx
\\
&=|(u_x)_r^\s(\tau)-(u_x)_r^\s(s)|^2\int_{B_r}\s\,dx
\\
&\geq r|(u_x)_r^\s(\tau)-(u_x)_r^\s(s)|^2.
\end{align*}
On the other hand, since
\[
|\p_x^k\phi|\leq C_kr^{-k-1}|(u_x)_r^\s(\tau)-(u_x)_r^\s(s)|,\quad \A k\in\Z_+,
\]
by integration by parts, H\"{o}lder's inequality and Young's inequality, we obtain
\begin{align*}
\int_s^\tau\int_{B_r}u_x\phi_{xxx}\,dxdt
&=-\int_s^\tau\int_{B_r}u_{xx}\phi_{xx}\,dxdt
\\
&\leq Cr^{-3}|(u_x)_r^\s(\tau)-(u_x)_r^\s(s)|\int_{Q_r}|u_{xx}|\,dxdt
\\
&\leq Cr^{-1/2}|(u_x)_r^\s(\tau)-(u_x)_r^\s(s)|\norm{u_{xx}}_{L^2(Q_r)}
\\
&\leq C|(u_x)_r^\s(\tau)-(u_x)_r^\s(s)|E_r^{1/2}
\\
&\leq\frac{r}{6}|(u_x)_r^\s(\tau)-(u_x)_r^\s(s)|^2+\frac{C}{r}M^2.
\end{align*}
For the nonlinear term,
\[
\abs{\int_{B_r}u_x^2\s_{xxx}\,dx}=\abs{-2\int_{B_r}u_xu_{xx}\s_{xx}\,dx}\leq Cr^{-2}\norm{u_{xx}}_{L^2(B_r)}\norm{u_x}_{L^2(B_r)}.
\]
Moreover, by H\"{o}lder's inequality, we have
\[
\norm{u_x}_{L^2(Q_r)}\leq |Q_r|^{1/5}\norm{u_x}_{L^{10/3}(Q_r)}=2r^{3/2}N_r.
\]
Therefore, by H\"{o}lder's inequality and Young's inequality,
we obtain
\begin{align*}
-\int_s^\tau\int_{B_r}u_x^2\phi_{xx}\,dxdt
&=\bigl((u_x)_r^\s(\tau)-(u_x)_r^\s(s)\bigr)\int_s^\tau\int_{B_r}u_x^2\s_{xxx}\,dxdt
\\
&\leq Cr^{-2}|(u_x)_r^\s(\tau)-(u_x)_r^\s(s)|\int_{-r^4}^{r^4}\norm{u_{xx}}_{L^2(B_r)}\norm{u_x}_{L^2(B_r)}\,dt
\\
&\leq Cr^{-2}|(u_x)_r^\s(\tau)-(u_x)_r^\s(s)|\norm{u_{xx}}_{L^2(Q_r)}\norm{u_x}_{L^2(Q_r)}
\\
&\leq C|(u_x)_r^\s(\tau)-(u_x)_r^\s(s)|E_r^{1/2}N_r
\\
&\leq\frac{r}{6}|(u_x)_r^\s(\tau)-(u_x)_r^\s(s)|^2+\frac{C}{r}M^2.
\end{align*}
For the forcing term, we have
\begin{align*}
\int_s^\tau\int_{B_r}f\phi\,dxdt
&\leq Cr^{-1}|(u_x)_r^\s(\tau)-(u_x)_r^\s(s)|\int_{Q_r}|f|\,dxdt
\\
&\leq Cr^{4-5/m}|(u_x)_r^\s(\tau)-(u_x)_r^\s(s)|\norm{f}_{L^m(Q_r)}
\\
&\leq C|(u_x)_r^\s(\tau)-(u_x)_r^\s(s)|F_r
\\
&\leq\frac{r}{6}|(u_x)_r^\s(\tau)-(u_x)_r^\s(s)|^2+\frac{C}{r}M^2.
\end{align*}
Combining the above estimates, we obtain
\[
r|(u_x)_r^\s(\tau)-(u_x)_r^\s(s)|^2\leq\frac{r}{2}|(u_x)_r^\s(\tau)-(u_x)_r^\s(s)|^2+\frac{C}{r}M^2,
\]
which gives \eqref{eqn.box-mean-time}.

By \eqref{eqn.box-mean-difference} and \eqref{eqn.box-mean-time},
we obtain
\[
|(u_x)_r^\s(\tau)-[u_x]_r^\s|^2\leq\frac{1}{2r^4}\int_{-r^4}^{r^4}|(u_x)_r^\s(\tau)-(u_x)_r^\s(s)|^2\,ds\leq\frac{C}{r^2}M^2.
\]
Combining this estimate with \eqref{eqn.box-mean-average} gives
\begin{align*}
|(u_x)_r^\s(\tau)|
&\leq|(u_x)_r^\s(\tau)-[u_x]_r^\s|+|[u_x]_r^\s|
\\
&\leq\frac{C}{r}M+\frac{C}{r}N_r
\\
&\leq\frac{C}{r}\bigl(E_r^{1/2}+E_r^{1/2}N_r+N_r+F_r\bigr).
\end{align*}
Taking the supremum over $\tau\in(-r^4,r^4)$ gives \eqref{eqn.box-mean}.

We next prove \eqref{eqn.box-osc-2} and \eqref{eqn.box-osc-10-3}.
By the triangle inequality and the Poincar\'{e} inequality,
\begin{align*}
\norm{u_x-(u_x)_r^\s}_{L^2(B_{\th r})}
&\leq\norm{u_x-(u_x)_{B_{\th r}}}_{L^2(B_{\th r})}+\norm{(u_x)_{B_{\th r}}-(u_x)_r^\s}_{L^2(B_{\th r})}
\\
&\leq C\th r\norm{u_{xx}}_{L^2(B_r)}+C(\th r)^{1/2}\int_{B_r}|u_{xx}|\,dx
\\
&\leq C\th^{1/2}r\norm{u_{xx}}_{L^2(B_r)}.
\end{align*}
Squaring both sides and integrating in time, we obtain
\[
\norm{u_x-(u_x)_r^\s}_{L^2(Q_{\th r})}\leq C\th^{1/2}r\norm{u_{xx}}_{L^2(Q_r)}=C\th^{1/2}r^{3/2}E_r^{1/2},
\]
which proves \eqref{eqn.box-osc-2}. Moreover, by H\"{o}lder's inequality,
\[
|(u_x)_r^\s(t)|^{10/3}\leq\frac{\int_{B_r}|u_x|^{10/3}\s\,dx}{\int_{B_r}\s\,dx}\leq\frac{C}{r}\int_{B_r}|u_x|^{10/3}\,dx.
\]
Integrating over $Q_{\th r}$ yields
\[
\int_{Q_{\th r}}|(u_x)_r^\s|^{10/3}\,dxdt\leq C\th\int_{Q_r}|u_x|^{10/3}\,dxdt.
\]
Thus, by the triangle inequality, we obtain
\begin{align*}
\norm{u_x-(u_x)_r^\s}_{L^{10/3}(Q_{\th r})}
&\leq\norm{u_x}_{L^{10/3}(Q_{\th r})}+\norm{(u_x)_r^\s}_{L^{10/3}(Q_{\th r})}
\\
&\leq C\norm{u_x}_{L^{10/3}(Q_r)}
\\
&\leq Cr^{1/2}N_r.
\end{align*}
This proves \eqref{eqn.box-osc-10-3} and completes the proof.
\end{proof}

We now combine the preceding estimates with Theorem~\ref{thm.Lorentz} to establish the following result.

\begin{proposition}[A regularity criterion involving two energy quantities]\label{prop.box-density}
There exist constants $\ve_3=\ve_3(m)>0$ and $r_0=r_0(m,f)\in(0,1)$ such that,
for any $0<r\leq r_0$, if
\begin{equation}\label{eqn.box-small}
\frac{1}{r^{7/5}}\int_{Q_r}(u_{xx}^2+|u_x|^{10/3})\,dxdt\leq\ve_3,
\end{equation}
then $u\in C^{\a,\a/4}(Q_{r^{27/25}/8})$.
\end{proposition}

\begin{proof}
Let $\ve_1$ be the constant from Theorem~\ref{thm.Lorentz} and let $\ve_3\in(0,1)$ be fixed later.
Since $m>3/2$, we have $4-5/m>0$.
Choose $r_0=r_0(m,f)\in(0,1)$ sufficiently small such that
\[
r_0^{4-5/m}\norm{f}_{L^m(Q_1)}\leq\ve_3.
\]
Hence, for any $0<r\leq r_0$, we have
\[
F_r\leq r^{4-5/m}\norm{f}_{L^m(Q_1)}\leq\ve_3.
\]
Fix $0<r\leq r_0$ and let $0<\th\leq1$.
By \eqref{eqn.box-lorentz}, \eqref{eqn.box-osc-2} and \eqref{eqn.box-osc-10-3}, we have
\begin{align*}
\norm{u_x-(u_x)_r^\s}_{L^{5/2,1}(Q_{\th r})}
&\leq C\norm{u_x-(u_x)_r^\s}_{L^2(Q_{\th r})}^{1/2}\norm{u_x-(u_x)_r^\s}_{L^{10/3}(Q_{\th r})}^{1/2}
\\
&\leq C\bigl(\th^{1/2}r^{3/2}E_r^{1/2}\bigr)^{1/2}\bigl(r^{1/2}N_r\bigr)^{1/2}
\\
&=Cr\th^{1/4}E_r^{1/4}N_r^{1/2}.
\end{align*}
By the embedding $L^\infty(Q_{\th r})\hookrightarrow L^{5/2,1}(Q_{\th r})$ and \eqref{eqn.box-mean}, we have
\begin{align*}
\norm{(u_x)_r^\s}_{L^{5/2,1}(Q_{\th r})}
&\leq C|Q_{\th r}|^{2/5}\sup_{t\in(-r^4,r^4)}|(u_x)_r^\s(t)|
\\
&\leq Cr\th^2\bigl(E_r^{1/2}+E_r^{1/2}N_r+N_r+F_r\bigr).
\end{align*}
Therefore,
\begin{align}
L_{\th r}[u]&=\frac{1}{\th r}\norm{u_x}_{L^{5/2,1}(Q_{\th r})} \nonumber
\\
&\leq\frac{C}{\th r}\bigl(\norm{(u_x)_r^\s}_{L^{5/2,1}(Q_{\th r})}+\norm{u_x-(u_x)_r^\s}_{L^{5/2,1}(Q_{\th r})}\bigr) \nonumber
\\
&\leq C\th\bigl(E_r^{1/2}+E_r^{1/2}N_r+N_r+F_r\bigr)+C\th^{-3/4}E_r^{1/4}N_r^{1/2}. \label{eqn.box-two}
\end{align}
It follows from \eqref{eqn.box-small} that
\[
E_r\leq\ve_3 r^{2/5},\quad N_r\leq\ve_3^{3/10}r^{-2/25}.
\]
Taking $\th=r^{2/25}$ in \eqref{eqn.box-two} and using $F_r\leq\ve_3$, we obtain
\begin{align*}
L_{r^{27/25}}[u]
&\leq Cr^{2/25}\bigl(\ve_3^{1/2}r^{1/5}+\ve_3^{4/5}r^{3/25}+\ve_3^{3/10}r^{-2/25}+\ve_3\bigr)
\\
&\quad+Cr^{-3/50}\bigl(\ve_3 r^{2/5}\bigr)^{1/4}\bigl(\ve_3^{3/10}r^{-2/25}\bigr)^{1/2}
\\
&\leq C\bigl(\ve_3^{1/2}r^{7/25}+\ve_3^{4/5}r^{1/5}+\ve_3^{3/10}+\ve_3 r^{2/25}+\ve_3^{2/5}\bigr)
\\
&\leq C\ve_3^{3/10}.
\end{align*}
Choose $\ve_3=\ve_3(m)\in(0,1)$ sufficiently small so that
\[
C\ve_3^{3/10}+\ve_3\leq\ve_1.
\]
Since $r^{27/25}\leq r_0$, we have $F_{r^{27/25}}[f]\leq\ve_3$. Thus,
\[
L_{r^{27/25}}[u]+F_{r^{27/25}}[f]\leq C\ve_3^{3/10}+\ve_3\leq\ve_1.
\]
By Theorem~\ref{thm.Lorentz}, we conclude that $u\in C^{\a,\a/4}(Q_{r^{27/25}/8})$.
This completes the proof.
\end{proof}

\begin{remark}
The idea of introducing the parameter $\th$ in the above proof is inspired by the work of Dong and Gu~\cite{DG14}
on partial regularity for the four-dimensional Navier--Stokes equations.
\end{remark}

\subsection{Estimate of the upper box dimension}

We now use the regularity criterion established in Proposition~\ref{prop.box-density} 
together with a covering argument to prove Theorem~\ref{thm.box}.

\begin{proof}[Proof of Theorem~\ref{thm.box}]
Fix a compact set $K\subset Q_1$ and write
\[
\mathcal{S}:=S_u^\a\cap K.
\]
If $\mathcal{S}=\emptyset$, the conclusion is trivial.
Thus, we may assume that $\mathcal{S}\neq\emptyset$.
Since the set of regular points is open in $Q_1$, 
the singular set $S_u^\a$ is relatively closed in $Q_1$.
Consequently, $\mathcal{S}$ is compact. 
Moreover, since $K$ is a compact subset of $Q_1$, 
there exists $r_K\in(0,1)$ such that $Q_r(z)\subset Q_1$ for every $z\in K$ and every $0<r<r_K$.

\smallskip

\emph{Step 1.}
Let $\ve_3>0$ and $r_0\in(0,1)$ be the constants from Proposition~\ref{prop.box-density}.
Set
\[
r_*:=\min\set{r_K,r_0}.
\]
By the translation invariance of \eqref{eqn.SGM-f} and Proposition~\ref{prop.box-density},
for any $z\in\mathcal{S}$ and any $0<r<r_*$,
\begin{equation}\label{eqn.box-density-lower}
\int_{Q_r(z)}(u_{xx}^2+|u_x|^{10/3})\,dxdt>\ve_3 r^{7/5},
\end{equation}
where $\ve_3$ and $r_*$ are independent of $z$.

\smallskip

\emph{Step 2.}
For $0<r<r_*$, 
let $\mathcal{M}_r$ be the largest number of pairwise disjoint cylinders of radius $r$ with centers in $\mathcal{S}$, 
and choose such a family
\[
\set{Q_r(z_i)}_{i=1}^{\mathcal{M}_r},\quad z_i=(x_i,t_i)\in\mathcal{S}.
\]
To justify this choice, observe that every such cylinder lies in $Q_1$ and has measure $4r^5$.
Therefore, every finite disjoint family has at most $|Q_1|/(4r^5)$ members.
Since the possible cardinalities are positive integers with a finite upper bound, 
the maximum $\mathcal{M}_r$ is finite and attained.
Hence, by \eqref{eqn.box-density-lower} and disjointness,
\begin{align*}
\ve_3\mathcal{M}_r r^{7/5}
&\leq
\sum_{i=1}^{\mathcal{M}_r}\int_{Q_r(z_i)}(u_{xx}^2+|u_x|^{10/3})\,dxdt
\\
&\leq\int_{Q_1}(u_{xx}^2+|u_x|^{10/3})\,dxdt=:\L<\infty.
\end{align*}
Then
\begin{equation}\label{eqn.box-count}
\mathcal{M}_r\leq\frac{\L}{\ve_3}r^{-7/5}.
\end{equation}

On the other hand, for $0<r<r_*$,
let $\mathcal{N}_r$ denote the minimum number of cylinders of radius $r$ centered in $\mathcal{S}$ that cover $\mathcal{S}$.
Such a finite covering exists since $\mathcal{S}$ is compact.
For $0<r<r_*/2$, we claim that
\begin{equation}\label{eqn.box-cover-pack}
\mathcal{N}_{2r}\leq\mathcal{M}_r.
\end{equation}
To this end, it suffices to show that $\mathcal{S}\subset\bigcup_{i=1}^{\mathcal{M}_r}Q_{2r}(z_i)$.
Suppose that there exists
\[
z_0=(x_0,t_0)\in\mathcal{S}\sm\bigcup_{i=1}^{\mathcal{M}_r}Q_{2r}(z_i).
\]
For any $i=1,2,\dots,\mathcal{M}_r$, we then have
\[
|x_0-x_i|\geq2r \quad \text{or} \quad \abs{t_0-t_i}\geq(2r)^4>2r^4.
\]
This implies that either the spatial balls $B_r(x_0)$ and $B_r(x_i)$ are disjoint 
or the time intervals $(t_0-r^4,t_0+r^4)$ and $(t_i-r^4,t_i+r^4)$ are disjoint.
Hence $Q_r(z_0)$ is disjoint from every $Q_r(z_i)$.
Adding this cylinder gives a disjoint family of $\mathcal{M}_r+1$ cylinders $\set{Q_r(z_i)}_{i=0}^{\mathcal{M}_r}$,
contradicting the definition of $\mathcal{M}_r$.
This proves \eqref{eqn.box-cover-pack}.
Applying \eqref{eqn.box-cover-pack} at radius $r/2$ together with \eqref{eqn.box-count} gives
\begin{equation}\label{eqn.box-covering}
\mathcal{N}_r\leq\mathcal{M}_{r/2}\leq\frac{2^{7/5}\L}{\ve_3}r^{-7/5}.
\end{equation}

\emph{Step 3.}
Fix $0<r<r_*$ and choose a covering $\mathcal{S}\subset\bigcup_{i=1}^{\mathcal N_r}Q_r(z_i)$ with $z_i\in\mathcal{S}$.
We claim that
\begin{equation}\label{eqn.box-neighborhood-cover}
\mathcal{S}_{r^4}\subset\bigcup_{i=1}^{\mathcal{N}_r}Q_{2r}(z_i).
\end{equation}
Indeed, for any $z=(x,t)\in\mathcal{S}_{r^4}$, there exists $z_0=(x_0,t_0)\in\mathcal{S}$ such that $|z-z_0|_{\R^2}<r^4$.
Then
\[
|x-x_0|<r^4,\quad |t-t_0|<r^4.
\]
Since $z_0\in\mathcal{S}$, there exists $i\in\set{1,2,\dots,\mathcal N_r}$ such that $z_0\in Q_r(z_i)$.
Therefore,
\[
|x-x_i|\leq|x-x_0|+|x_0-x_i|<r^4+r<2r
\]
and
\[
|t-t_i|\leq|t-t_0|+|t_0-t_i|<2r^4<(2r)^4.
\]
Thus $z\in Q_{2r}(z_i)$, which proves \eqref{eqn.box-neighborhood-cover}.
By \eqref{eqn.box-covering} and \eqref{eqn.box-neighborhood-cover}, we obtain
\[
|\mathcal{S}_{r^4}|\leq\sum_{i=1}^{\mathcal{N}_r}|Q_{2r}(z_i)|=128\mathcal{N}_r r^5\leq Cr^{18/5},
\]
where $C$ is independent of $r$. 
Setting $\d=r^4$, we conclude that
\[
|\mathcal{S}_\d|\leq C\d^{9/10}, \quad 0<\d<r_*^4.
\]
Since $\log\d<0$ for $0<\d<1$, we have
\[
\frac{\log|\mathcal{S}_\d|}{\log\d}\geq\frac{9}{10}+\frac{\log C}{\log\d}.
\]
Taking the lower limit as $\d\to0$ gives
\[
\liminf_{\d\to0}\frac{\log|\mathcal{S}_\d|}{\log\d}\geq\frac{9}{10}.
\]
Therefore,
\[
\ol{\dim}_B(S_u^\a\cap K)=\ol{\dim}_B(\mathcal{S})\leq2-\frac{9}{10}=\frac{11}{10},
\]
as required.
\end{proof}

\section*{Acknowledgments}
This work was  partially supported by the National Natural Science Foundation of China (Nos.~12171389 and 11801015).

\section*{Conflict of Interest}
The author declares that there is no conflict of interest.

\section*{Data availability}
No data was used for the research described in this article.

\end{document}